\documentclass[11pt]{amsart}
\usepackage[a4paper,hmargin=26mm,vmargin=25mm]{geometry}
\usepackage{amsmath,amssymb,amsthm,mathtools}
\usepackage[T1]{fontenc}
\usepackage{lmodern}
\usepackage{booktabs}
\usepackage{array}
\usepackage{enumitem}
\usepackage{microtype}
\usepackage{xcolor}
\definecolor{linkblue}{RGB}{22,65,110}
\usepackage[colorlinks=true,allcolors=linkblue,bookmarksnumbered=true]{hyperref}
\hypersetup{pdftitle={Exotic smooth structure detected by a four-dimensional state sum},
  pdfauthor={Gerald H\"ohn},
  pdfkeywords={state sums, exotic smooth structures, four-manifolds, time reversal, Pachner moves}}
\setlist{itemsep=2pt,topsep=4pt}
\newtheorem{theorem}{Theorem}[section]
\newtheorem{proposition}[theorem]{Proposition}
\newtheorem{lemma}[theorem]{Lemma}
\newtheorem{corollary}[theorem]{Corollary}
\theoremstyle{definition}
\newtheorem{definition}[theorem]{Definition}
\newtheorem{remark}[theorem]{Remark}
\numberwithin{equation}{section}

\newcommand{\F}{\mathbb F}
\newcommand{\Q}{\mathbb Q}
\newcommand{\Z}{\mathbb Z}
\newcommand{\C}{\mathbb C}
\newcommand{\RP}{\mathbb{RP}}
\newcommand{\N}{N}
\newcommand{\cL}{\mathcal L}
\newcommand{\cH}{\mathcal H}
\newcommand{\cR}{\mathcal R}
\newcommand{\ov}{\overline}
\DeclareMathOperator{\SO}{SO}
\DeclareMathOperator{\SU}{SU}
\newcommand{\UT}{\widetilde U}

\title[Exotic smooth structure detected by a state sum]{Exotic smooth structure
detected by\\ a four-dimensional state sum}
\author{Gerald H\"ohn}
\address{Department of Mathematics, Kansas State University, Manhattan, KS 66506, USA}
\email{gerald@monstrous-moonshine.de}
\subjclass[2020]{Primary 57K41, 57R56. Secondary 57K40, 18M20, 81T45}
\keywords{State sums, exotic smooth structures, time reversal, Pachner moves}
\date{December 2026}

\begin{document}

\begin{abstract}
A finite state sum on triangulations distinguishes two homeomorphic
closed four-manifolds with inequivalent smooth structures. We use the
bosonic shadow of the fermionic state sum of Tata, Kobayashi, Bulmash
and Barkeshli at trivial fermionic background. The four labels are the
simple objects of the even part of $\SU(2)_6$. Time reversal allows us
to treat nonorientable manifolds. We prove invariance under changes of
triangulation, branching and local orientation frames.

The key to the Pachner identities is positivity. Fifteen isometry
identities for a single $4$-simplex bound the norms of the two boundary
vectors of each move by one. A single closed contraction gives inner
product one for every move, forcing the vectors to agree. We verify
these inputs by computer in exact arithmetic.

Over $\F_{113}$ we prove a connected-sum formula and obtain the values
$30$ and $83$ from three summand calculations. Regina's documented
constructions identify the pair with Kreck's $\RP^4\#11(S^2\times S^2)$
and $\RP^4\#\mathrm{K3}$, respectively. The distinction persists under
stabilisation by $S^2\times S^2$.
\end{abstract}

\maketitle

\section{Introduction}

Can a finite state sum on a triangulation detect exotic smooth structure
on a closed four-manifold? In 1993 Crane and Yetter \cite[Section~4]{CY}
proposed evaluating their state sum at small roots of unity on
homeomorphic but non-diffeomorphic four-manifolds. B\"arenz
\cite{Baerenz} later asked the general existence question.
We give an affirmative answer for a nonorientable pair, confirming a
prediction of Tata, Kobayashi, Bulmash and Barkeshli
\cite[Section~VIII.C]{TKBB}.

\subsection{The result}
Let $B$ be the state sum of Section~\ref{sec:statesum} and $B_{113}$
its specialisation to $\F_{113}$. Denote the triangulations \texttt{rp4()},
\texttt{s2xs2()} and \texttt{k3()} in Regina~7.4.1 \cite{Regina} by
$X_R$, $X_H$ and $X_K$, respectively. Put
\[
 M_0=X_R\#\underbrace{X_H\#\cdots\#X_H}_{11},\qquad M_1=X_R\#X_K .
\]

\begin{theorem}\label{thm:main}
The state sum $B_{113}$ is an invariant of closed piecewise linear
\textup{(PL)} $4$-manifolds with the following properties.
\begin{enumerate}[label=\textup{(\alph*)}]
\item $B_{113}(X_R)=99$, $B_{113}(X_H)=2$ and $B_{113}(X_K)=99$.
\item For closed connected PL $4$-manifolds $M,N$ we have
 $B_{113}(M\#N)=B_{113}(M)\,B_{113}(N)$. In particular,
 \[
 B_{113}(M_0)=99\cdot 2^{11}=30,\qquad B_{113}(M_1)=99\cdot 99=83 .
 \]
\item $M_0$ and $M_1$ are homeomorphic.
\end{enumerate}
Consequently $M_0$ and $M_1$ are homeomorphic but not PL homeomorphic, and
their smoothings are not diffeomorphic.
\end{theorem}

The example is due to Kreck \cite{Kreck}. The K3 surface and the connected
sum of eleven copies of $S^2\times S^2$ have different intersection forms.
Taking the connected sum of each with $\RP^4$ makes them homeomorphic.
Yet the inequality $B_{113}(X_K)=99\ne14=2^{11}$ survives this operation,
since the common summand multiplies both values by the same nonzero factor.

The three generalised triangulations in Regina's class \texttt{Example4}
have $4$, $6$ and $54$ pentachora ($4$-simplices), respectively. Contracting
these three networks suffices. The product formula gives the values in
(b) for the connected sums, whose triangulations in
Section~\ref{sec:sum-triangulations} have $262$ and $90$ pentachora.

The proof of (c) uses the vertex links, fundamental groups and
intersection forms computed in Section~\ref{sec:topology}.
Identifying the \emph{smooth} manifolds with Kreck's pair also uses
two edge collapses for $X_R$ (Proposition~\ref{prop:rp4}) and Burke's
documented constructions of $X_H$ and $X_K$ from the standard
$S^2\times S^2$ and K3 surface (Section~\ref{sec:provenance}).

\begin{corollary}[Stable non-diffeomorphism]\label{cor:stable}
For every $k\ge0$, the manifolds $M_0\#k(S^2\times S^2)$ and
$M_1\#k(S^2\times S^2)$ are not PL homeomorphic, and their compatible
smoothings are not diffeomorphic.
\end{corollary}
\begin{proof}
By the identification of $X_H$ with $S^2\times S^2$, each
stabilisation multiplies both values in Theorem~\ref{thm:main}(b) by
$2$. Since $2$ is a unit in $\F_{113}$, the values remain distinct.
\end{proof}
Kreck proved stable non-diffeomorphism for this pair
\cite[pp.~248, 259]{Kreck}. The corollary recovers it from the state sum.

\subsection{The role of time reversal}
Crane, Kauffman and Yetter \cite{CKY} expressed the original
Crane--Yetter invariant in terms of the signature and Euler
characteristic. They extended this calculation to modular categories
and asked whether a modification could detect smooth structure
\cite[Sections~1 and~6]{CKYstate}.
Reutter \cite{Reutter} proved that semisimple \emph{oriented}
four-dimensional topological field theories cannot distinguish closed
oriented smooth four-manifolds related by an orientation-preserving
homeomorphism. This applies in particular to the Crane--Yetter theories
of ribbon fusion categories.

Debray \cite{Debray} observed that averaging the exponentiated
$\eta$-invariant over the two $\mathrm{Pin}^+$ structures distinguishes
$\RP^4$ from the Cappell--Shaneson fake $\RP^4$ \cite{CS}.
He suggested that this invariant should admit a state-sum description.
More generally, for closed connected four-manifolds with finite
fundamental group, Reutter and Schommer-Pries characterised
indistinguishability by semisimple field theories in terms of stable
diffeomorphism \cite{RSP}. Their unoriented examples are finite path
integrals defined in homotopy-theoretic terms.

Our state sum is the bosonic shadow, at trivial fermionic background
$f=0$, of the construction of Tata et al.\ \cite{TKBB} for the
super-modular category $\SO(3)_3$, the even part of $\SU(2)_6$.
Its time-reversal symmetry allows the local orientation to change along
an edge. Tata et al.\ \cite[Section~VIII.C]{TKBB} argued via the
$\eta$-invariant of the $\mathrm{Pin}^+$ Dirac operator \cite{Stolz}
that their fermionic theory should distinguish $\RP^4$ from its fake
counterpart. They left open the required bordism invariance and
suggested a direct calculation on a triangulation of the fake $\RP^4$.
We verify their prediction that the bosonic shadow alone detects exotic
smooth structure, using Kreck's pair. The key evaluation is on K3,
also singled out by Debray, Ye and Yu in their work on anomaly
indicators \cite[Section~7]{DYY}.

For compact orientable four-manifolds with boundary, Ren and Willis
gave an analysis-free proof of the existence of exotic pairs using
Khovanov skein lasagna modules of knot traces \cite{RW}.
To our knowledge, Theorem~\ref{thm:main} gives the first separation of a
closed exotic pair by direct tensor contractions of a finite local
Pachner-invariant state sum and a proved gluing formula.

\subsection{Outline of the proof}
The sum runs over labellings of triangles and tetrahedra. Each
pentachoron contributes a product of $F$- and $R$-symbols and
time-reversal phases, summed over two local labels.

The two sides of a Pachner move are complementary balls in
$\partial\Delta^5$. Each ball gives a vector indexed by boundary
labellings. After we conjugate one vector, the Hermitian inner product
is the same closed sum $C_6$ for every move. We show that attaching a
pentachoron along one or two facets acts by an isometry and attaching
it along the complementary facets acts by an adjoint. Both vectors
therefore have norm at most one. The computation $C_6=1$ forces them
to coincide. We use positivity over $\C$ before specialising to a
finite field (Section~\ref{sec:pachner}). Sections~\ref{sec:flatT}
and~\ref{sec:refine} then treat local frames and branchings.

The triangulation $X_K$ admits no branching. The re-ordering law of
Section~\ref{sec:reorder} lets us choose vertex orders separately on
its $54$ pentachora and change bases on their shared tetrahedra.
This avoids subdivision and makes the K3 contraction feasible.
Sections~\ref{sec:gluing}--\ref{sec:topology} give the product formula,
the three evaluations and the homeomorphism.

Appendix~\ref{app:comp} lists the computer-assisted steps and gives
instructions for reproducing them \cite{ComputationalSupplement}.
The calculation at $257$ and the direct Pachner comparisons in
Remark~\ref{rem:direct} are additional checks.

\section{The local data}\label{sec:data}

\subsection{Fusion rules and dimensions}
The label set is $\cL=\{0,2,4,6\}$ (doubled spins), with fusion multiplicities
\[
 \N_{ab}^c=1 \iff |a-b|\le c\le\min(a+b,12-a-b),\qquad \N_{ab}^c=0 \text{ otherwise}.
\]
A triple $(a,b,c)$ is \emph{admissible} if $\N_{ab}^c=1$.
All labels are self-dual, and $6$ is a transparent fermion. Put
$u=\sqrt{1+\sqrt2}>0$. The quantum dimensions and the global dimension are
\[
 (d_0,d_2,d_4,d_6)=(1,u^2,u^2,1),\qquad D^2=\sum_a d_a^2=8+4\sqrt2=4(1+u^2),\quad D>0.
\]
The dimensions $d_a$, the $F$- and $R$-symbols and the time-reversal
phases lie in $\cR=\Z[\tfrac12,u,i]/(u^4-2u^2-1,\;i^2+1)$.
We adjoin $D$ for odd powers of $D$. Formal conjugation fixes $u$ and
$D$ and sends $i\mapsto-i$.

\subsection{Recoupling and braiding}
Put $r=\sqrt{2+\sqrt2}$. The quantum integers at $q_0=e^{\pi i/8}$ are
$([0],\dots,[7])=(0,1,r,u^2,\sqrt2\,r,u^2,r,1)$. Write $[0]!=1$ and
$[n]!=\prod_{j=1}^n[j]$, and take positive real square roots in
$\Delta$ and the dimension factors. For an admissible triple put
\[
 \Delta(a,b,c)^2=\frac{[\frac{a+b-c}{2}]!\,[\frac{a-b+c}{2}]!\,[\frac{-a+b+c}{2}]!}{[\frac{a+b+c}{2}+1]!}.
\]
Write $F(a,b,c;q;e,h)=(F^{abc}_q)_{eh}$. It vanishes unless $(a,b,e)$, $(e,c,q)$,
$(b,c,h)$ and $(a,h,q)$ are admissible, in which case
\[
 \begin{aligned}
F(a,b,c;q;e,h)={}&(-1)^{\frac{a+b+c+q}{2}}\sqrt{[e+1][h+1]}\,
\Delta(a,b,e)\Delta(c,q,e)\Delta(b,c,h)\Delta(a,q,h)\\
&\mathrel{\phantom{=}}\cdot
\sum_{z}\frac{(-1)^z[z+1]!}{\prod_{j=1}^4[z-A_j]!\prod_{j=1}^3[C_j-z]!}.
\end{aligned}
\]
Here $A=(\frac{a+b+e}2,\frac{c+q+e}2,\frac{b+c+h}2,\frac{a+q+h}2)$,
$C=(\frac{a+b+c+q}2,\frac{a+c+e+h}2,\frac{b+q+e+h}2)$, and $z$ runs from
$\max A$ to $\min(C_1,C_2,C_3,6)$. With $\zeta_8=(1+i)/\sqrt2$,
\[
 R(a,b;c)=(-1)^{\frac{a+b-c}2}\,\zeta_8^{\,(c(c+2)-a(a+2)-b(b+2))/8}
\]
on admissible triples, and $R=0$ otherwise. There are $224$ nonzero $F$ and
$24$ nonzero $R$. The tables satisfy the pentagon and hexagon equations,
unitarity and ribbon balance.

\subsection{Time reversal}
The symmetry $\mathbf T$ acts by $T(0)=0$, $T(2)=4$, $T(4)=2$, $T(6)=6$. The phase
$U(a,b;c)=U_{\mathbf T}(a,b;c)$ vanishes on inadmissible triples. It equals $i$
on $(2,4,6),(4,6,2),(6,2,4),(2,2,2),(4,4,4)$. It equals $-i$ on
$(2,6,4),(6,4,2),(4,2,6)$ and on all permutations of $(2,2,4)$ and $(2,4,4)$, and
it equals $1$ on all other admissible triples. Finally, $e_a:=\eta_a(\mathbf T,\mathbf T)$
equals $-1$ for $a=6$ and $1$ otherwise. Write $\UT(a,b;c):=U(Ta,Tb;Tc)$. The
data satisfy the following identities, the first whenever its four fusion
triples are admissible and the other two on admissible triples.
\begin{align}
 F(Ta,Tb,Tc;Tq;Te,Th)&=\ov{F(a,b,c;q;e,h)}\;\frac{\UT(b,c;h)\,\UT(a,h;q)}{\UT(a,b;e)\,\UT(e,c;q)},\label{eq:T2}\\
 \frac{U(Tb,Ta;Tc)}{U(Ta,Tb;Tc)}\,R(Ta,Tb;Tc)&=\ov{R(a,b;c)},\label{eq:T3}\\
 U(a,b;c)\,\ov{U(Ta,Tb;Tc)}&=e_ae_b/e_c .\label{eq:T4}
\end{align}

\subsection{Specialisations}
We use the following solutions of the defining relations in the two finite fields.
\[
\begin{array}{c|ccccc}
 p & u & i & \sqrt2=u^2-1 & D & D^2\\\hline
 113 & 17 & 15 & 62 & 16 & 30\\
 257 & 33 & 16 & 60 & 48 & 248
\end{array}
\]
All denominators in the tables are units at both primes. We conjugate
\emph{before} specialising, since $\F_p$ has no automorphism sending
$i$ to $-i$.

\section{The state sum}\label{sec:statesum}

\subsection{Triangulations}
A \emph{generalised triangulation} $K$ consists of finitely many
$4$-simplices with their facets paired by affine maps. We require
embedded open faces, trivial face stabilisers and PL spheres as links
of all proper faces. Thus $|K|$ is a closed PL $4$-manifold.
Distinct faces can have the same vertices, but no face may be
identified with itself by a nontrivial symmetry.

A \emph{branching} orders the vertices of each pentachoron compatibly
with the facet pairings. Indices such as $i<j<k<l$ refer to this
local order. Each triangle $ijk$ carries a label $a_{ijk}\in\cL$
and each tetrahedron $ijkl$ a channel $b_{ijkl}\in\cL$.

\subsection{Orientation background}
Choose a local orientation, or \emph{frame}, at each vertex. Put
$g_{ij}=0$ if transport along $ij$ takes the frame at $i$ to that at
$j$, and $g_{ij}=1$ otherwise. Then $g$ represents $w_1$ and is flat,
i.e.\ $g_{ij}+g_{jk}=g_{ik}$ in $\Z/2$ on every triangle. A loop
edge may have $g_{ij}=1$.

We express each label in the frame at the last vertex of its face.
Write $m_\sigma$ and $l_\tau$ for the last vertices of a pentachoron
$\sigma$ and a facet $\tau$, and $p(\sigma,\tau)$ for the position
of the omitted vertex, numbered from zero. The sign $\epsilon_\sigma$
compares the order of $\sigma$ with the frame at $m_\sigma$.
The two incidences of $\tau$ induce opposite orientations in its frame,
so
\begin{equation}\label{eq:orient}
 \epsilon_\sigma(-1)^{p(\sigma,\tau)+g_{l_\tau m_\sigma}}=
 -\epsilon_{\sigma'}(-1)^{p(\sigma',\tau)+g_{l_\tau m_{\sigma'}}}.
\end{equation}
Here $g_{l_\tau m_\sigma}=0$ when the last vertex occurrences coincide.
On an oriented manifold we may take $g=0$ and the ordinary orientation signs.

\subsection{The local tensor}
A labelling is admissible if on every tetrahedron $ijkl$
\[
 \N_{a_{ijl},a_{jkl}}^{b_{ijkl}}=\N_{a_{ikl},\,T^{g_{kl}}a_{ijk}}^{b_{ijkl}}=1 .
\]
For a positively signed ordered pentachoron $01234$, put
$\widetilde a_{012}=T^{g_{24}}a_{012}$. Its weight is
\begin{equation}\label{eq:Z}
\begin{split}
Z^+_g(01234)= \Phi\sum_{x,y}d_x\;&
F(a_{024},a_{234},\widetilde a_{012};x;b_{0234},y)\,R(\widetilde a_{012},a_{234};y)\\
&\cdot\ov{F(a_{024},\widetilde a_{012},a_{234};x;b_{0124},y)}\\
&\cdot F(a_{014},a_{124},a_{234};x;b_{0124},b_{1234})\,
\ov{F(a_{014},a_{134},T^{g_{34}}a_{123};x;b_{0134},b_{1234})}\\
&\cdot F(a_{034},T^{g_{34}}a_{013},T^{g_{34}}a_{123};x;b_{0134},T^{g_{34}}b_{0123})\\
&\cdot\ov{F(a_{034},T^{g_{34}}a_{023},\widetilde a_{012};x;b_{0234},T^{g_{34}}b_{0123})},
\end{split}
\end{equation}
where
\[
 \Phi=e_{a_{012}}^{\,g_{23}g_{34}}\;
 \Bigl[\frac{U_{g_{34}}(a_{013},a_{123};b_{0123})}{U_{g_{34}}(a_{023},T^{g_{23}}a_{012};b_{0123})}\Bigr]^{\ast g_{34}},
 \qquad U_0=1,\ U_1=U,
\]
with $z^{\ast0}=z$ and $z^{\ast1}=\ov z$. Put $Z^-_g=\ov{Z^+_g}$
and $W^\pm=Z^\pm_0$. Thus $W=W^+$ is the tensor of
\cite[arXiv v2, p.~29, Eq.~(96)]{TKBB} with $f=0$.

\begin{remark}\label{rem:typo}
In the second $F$-symbol of \eqref{eq:Z} the argument
$\widetilde a_{012}=T^{g_{24}}a_{012}$ is forced by the neighbouring $R$-symbol and by
the channel $b_{0124}$, which involve $\widetilde a_{012}$. The formula printed in
\cite[arXiv v2, p.~29, Eq.~(96)]{TKBB} has $a_{012}$ in this position.
The two expressions agree for $g=0$. Equation~(95) there gives the
diagrammatic normalisation.
\end{remark}

\subsection{The closed sum}
For a branched generalised triangulation $K$ with compatible $(g,\epsilon)$, put
\begin{equation}\label{eq:B}
 B(K)=D^{\,2(N_0-N_1)-\chi(K)}\sum_{a,b}
 \frac{\prod_{t\in K_2}d_{a_t}}{\prod_{\tau\in K_3}d_{b_\tau}}
 \prod_{\sigma\in K_4}Z_{g,\sigma}^{\epsilon_\sigma},
\end{equation}
where $N_i=|K_i|$ counts the $i$-simplices and the sum runs over
admissible labellings. We write $B_p$ for the image of $B\in\cR[D]$
under the specialisation of Section~\ref{sec:data}.

\begin{theorem}\label{thm:invariance}
$B$, and hence each $B_p$, depends only on the PL homeomorphism type of the
closed $4$-manifold $|K|$. It is independent of the triangulation, the
branching, the frames and the representative $g$ of $w_1$.
\end{theorem}

The proof occupies Sections~\ref{sec:pachner}--\ref{sec:refine}.

\section{Pachner identities from unitarity}\label{sec:pachner}

We first treat $g=0$. Work in $\mathbb K(i)\subset\C$, where
$\mathbb K=\Q(u,D)\subset\mathbb R$ and $u,D>0$. Formal conjugation
is then complex conjugation.

\subsection{Boundary vectors}
We split each boundary weight equally between the pieces to be glued.
For a branched oriented piece $X$ let $\cH(\partial X)$ have orthonormal
basis indexed by admissible boundary labellings $\lambda$.
The Hermitian product is conjugate-linear in its first variable.
Define the boundary vector by
\begin{equation}\label{eq:Psi}
 \Psi_X(\lambda)=D^{E(X)}\sqrt{\mu_{\partial X}(\lambda)}
 \sum_{\text{interior labels}}\frac{\prod_{\text{int.\ }t}d_{a_t}}{\prod_{\text{int.\ }\tau}d_{b_\tau}}
 \prod_{\sigma\subset X}W_\sigma^{\epsilon_\sigma},
\end{equation}
where $\mu_{\partial X}$ is the product of the boundary triangle dimensions
divided by the product of the boundary tetrahedron dimensions, and
\[
 E(X)=2\bigl(N_0(X)-N_1(X)\bigr)-\bigl(N_0(\partial X)-N_1(\partial X)\bigr)-\chi(X).
\]
Gluing along the whole boundary with matching orders restores the
interior weights and adds the exponents to give the exponent in
\eqref{eq:B}. Thus gluing pairs the vectors \emph{bilinearly}.
Reversing the orientation of $X$ conjugates $\Psi_X$.

\subsection{Attachment operators}
Let $S$ be a nonempty proper set of facets of the ordered $4$-simplex, $P_S$ their
union (a $3$-ball), $\bar S$ the complement, and $\Gamma=\partial P_S=\partial P_{\bar S}$.
For a labelling $e$ of the triangles of $\Gamma$, let $\cH_S(e)$ have as
orthonormal basis the admissible labellings $x$ of the interior triangles and the
tetrahedra of $P_S$. Let $\mu_S(x)$ be the product of the interior triangle
dimensions of $P_S$ divided by the product of its tetrahedron dimensions. Put
$\kappa_1=\kappa_4=3$, $\kappa_2=\kappa_3=1$, and for $r=|S|$
\[
 A_S^\epsilon(y,x;e)=D^{-\kappa_r}\sqrt{\mu_S(x)\,\mu_{\bar S}(y)}\;W^\epsilon(x,y,e)
 \colon\ \cH_S(e)\to\cH_{\bar S}(e).
\]
For each fixed interface labelling $e$, attaching a pentachoron to $X$
along $P_S\subset\partial X$ acts by
$\Psi_X\mapsto(A_S^\epsilon\otimes\mathrm{id})\Psi_X$.
Indeed, the face counts give $\Delta E=-\kappa_r$, the two square roots
of $\mu_S(x)$ combine to the interior weight, and the labels outside
$P_S$ are unchanged.

\begin{lemma}[Isometry identities]\label{lem:isometry}
For each of the five singletons and the ten two-element sets $S$, for both
signs $\epsilon$, and for every interface labelling $e$,
\begin{equation}\label{eq:isometry}
 (A_S^\epsilon)^\dagger A_S^\epsilon=\mathrm{id}_{\cH_S(e)} .
\end{equation}
Equivalently, gluing two copies of the ordered pentachoron with opposite signs
along $\bar S$, and summing all labels except those of $P_S$ and $\Gamma$, gives
$D^{2\kappa_r}\mu_S(x)^{-1}\delta_{x,x'}$ on admissible states and $0$ elsewhere.
\end{lemma}

\begin{proof}
We verified the fifteen identities for $\epsilon=+1$ in $\cR$ by
comparing all coordinates of the unnormalised contractions.
Formal conjugation gives the case $\epsilon=-1$.
The result has $160$ nonzero entries among $4^6$ coordinates for
$|S|=1$, and $7424$ among $4^{12}$ for $|S|=2$. All $30$ sign/set cases were
also checked over each of $\F_{113}$ and $\F_{257}$.
\end{proof}

\begin{lemma}[Contractions]\label{lem:contraction}
Every $A_S^\epsilon$ satisfies $\|A_S^\epsilon v\|\le\|v\|$.
\end{lemma}

\begin{proof}
For $|S|\le2$ the operator is an isometry by Lemma~\ref{lem:isometry}.
Since the normalising factors are real and symmetric in $S,\bar S$,
$A_S^\epsilon=(A_{\bar S}^{-\epsilon})^\dagger$. For $|S|\ge3$ this
is the adjoint of an isometry and hence a contraction.
\end{proof}

\subsection{Norms of facet balls}
Let $F_j$ be the facet opposite $j$ in the ordered $5$-simplex
$012345$, oriented as part of $\partial\Delta^5$. For each nonempty
proper $I\subset\{0,\dots,5\}$ the union $B_I=\bigcup_{j\in I}F_j$
and the complementary union $B_{I^c}$ form a Pachner move. Indeed,
$B_I=\partial\Delta(I)*\Delta(I^c)$ is a $4$-ball with
$\partial B_I=\partial\Delta(I)*\partial\Delta(I^c)=\partial B_{I^c}$.

\begin{lemma}\label{lem:norm}
$\|\Psi_{B_I}\|\le1$ for every nonempty proper $I$.
\end{lemma}

\begin{proof}
For one pentachoron take a single facet as source and denote its
channel by $z$. For fixed labels on its four triangles, each admissible
column of $A_S^\epsilon$ has norm one by \eqref{eq:isometry}.
Summing the remaining weights over the two pairs of triangles gives
\[
 \|\Psi_{\Delta^4}\|^2
 =D^{-6}\sum_z\Bigl(\sum_{a,b}d_ad_b\N_{ab}^z\Bigr)^2
 =D^{-6}\sum_z(d_zD^2)^2=1 .
\]
Here we used the fusion rules and $d^2=1+2d$ for $d=u^2$.

Adding the facets of $I$ one at a time, the $(r+1)$-st facet meets the
union of the previous ones in exactly $r$ of its own facets, $1\le r\le4$. So
each step is an attachment, and Lemma~\ref{lem:contraction} applies.
\end{proof}

\begin{lemma}[The closed contraction]\label{lem:C6}
The closed sum on the six facets of $\partial\Delta^5$, with $f$-vector
$(6,15,20,15,6)$, is
\begin{equation}\label{eq:C6}
 C_6=D^{-20}\sum_{\text{all labels}}\frac{\prod_t d_{a_t}}{\prod_\tau d_{b_\tau}}
 \prod_{\sigma\subset\partial\Delta^5}W_\sigma^{\epsilon_\sigma}=1 .
\end{equation}
\end{lemma}
\begin{proof}
Exact contraction in $\cR$ gives the unnormalised sum
$79\,792\,439\,296\,u^2+33\,051\,115\,520=(4+4u^2)^{10}=D^{20}$.
\end{proof}

\begin{theorem}\label{thm:pachner}
For every nonempty proper $I$, $\Psi_{B_I}=\ov{\Psi_{B_{I^c}}}$ in every
boundary coordinate. Equivalently, every ordered $1$--$5$, $2$--$4$ and $3$--$3$
Pachner move preserves the boundary tensor, for both orientations and all
labels on the boundary. All $62$ ordered facet partitions are covered.
\end{theorem}

\begin{proof}
Put $L=\Psi_{B_I}$ and $R=\ov{\Psi_{B_{I^c}}}$. Gluing gives
$\langle R,L\rangle=C_6=1$, and $\|L\|,\|R\|\le1$ by Lemma~\ref{lem:norm}. Hence
\[
 0\le\|L-R\|^2=\|L\|^2+\|R\|^2-2\,\mathrm{Re}\langle R,L\rangle\le0 .
\]
Thus $L=R$. Cancelling the common boundary weights leaves the
factors $D^8$, $D^2$ and $1$ for the $1\to5$, $2\to4$ and $3\to3$
moves, respectively. These are precisely compensated by the
normalisation in \eqref{eq:B}. The identities now lie in $\cR$ and
specialise to both finite fields of Section~\ref{sec:data}.
\end{proof}

\begin{remark}\label{rem:direct}
As a separate check, we contracted the two balls directly over
$\F_{113}$ for three choices of $I$. The tables agreed in every
coordinate. The following counts refer to one side of each move.
\begin{center}
\begin{tabular}{@{}cccrr@{}}
\toprule
Move & $I$ & Orientation & Boundary labels & Nonzero entries\\
\midrule
$1$--$5$ & $\{5\}$ & both & $15$ & $411\,904$\\
$2$--$4$ & $\{4,5\}$ & induced & $24$ & $914\,798\,592$\\
$3$--$3$ & $\{3,4,5\}$ & induced & $27$ & $14\,338\,617\,344$\\
\bottomrule
\end{tabular}
\end{center}
Here the induced orientation is that of $\partial\Delta^5$.
\end{remark}

\section{The orientation background}\label{sec:flatT}

On a ball we can trivialise $g$. The resulting tetrahedral phases
cancel in the interior and agree on the two sides of a move.
For changes of frame on a closed manifold we must obtain cancellation
without a global trivialisation.

\subsection{Untwisting on a ball}
On an admissibly labelled tetrahedron $\tau=ijkl$ write
\[
 \alpha_g(a,b)_\tau=
 \frac{U(a_{ijl},a_{jkl};b_{ijkl})}
      {U(a_{ikl},T^{g_{kl}}a_{ijk};b_{ijkl})}.
\]
We use additive coboundaries for $\Z/2$-valued cochains and
multiplicative ones for phases. In particular,
$(\delta q)_{01234}=q_{1234}q_{0234}^{-1}q_{0134}q_{0124}^{-1}q_{0123}$.

\begin{lemma}[Untwisting]\label{lem:untwist}
On an ordered pentachoron with flat $g$, choose $h$ with
$g_{ij}=h_i+h_j$. For an admissible labelling put
\[
 A_{ijk}=T^{h_k}a_{ijk},\qquad B_{ijkl}=T^{h_l}b_{ijkl},\qquad
 q_h(\tau)=\left(\frac{e_{a_{ijk}}^{\,g_{kl}}}{\alpha_g(a,b)_\tau}\right)^{h_l}.
\]
Then
\[
 \bigl(Z^+_g(a,b)\bigr)^{\ast h_4}=(\delta q_h)_{01234}\,Z^+_0(A,B).
\]
\end{lemma}

\begin{proof}
\emph{The case $h_4=0$.}
In \eqref{eq:Z} each $F$- and $R$-symbol becomes the corresponding
symbol for $A,B$. The four facets containing $4$ have $q_h=1$ and
$q_h(0123)=\Phi$. Thus the identity holds term by term.

\emph{Uniform time reversal.}
To pass to the other case, we first apply $T$ to every label at $g=0$.
In $\ov{Z_0^+(Ta,Tb)}$ relabel $x,y$ by $T$ and apply
\eqref{eq:T2} and \eqref{eq:T3} to the six $F$-symbols and the
$R$-symbol. All phases involving $x$ or $y$ cancel. Grouping the
remaining factors by tetrahedron gives
\[
 \frac{P_{0234}P_{0124}}{P_{1234}P_{0134}P_{0123}},
 \qquad P_\tau=\alpha_0(Ta,Tb)_\tau .
\]
For instance $P_{0234}=\UT(a_{024},a_{234};b_{0234})/
\UT(a_{034},a_{023};b_{0234})$. Hence
\begin{equation}\label{eq:uniform-T}
 \ov{Z_0^+(Ta,Tb)}
 =\frac{Z_0^+(a,b)}{\delta\alpha_0(Ta,Tb)} .
\end{equation}

\emph{The case $h_4=1$.}
Put $\bar h=h+1$. This is another primitive of $g$ and gives
untwisted labels $TA,TB$. To compare the phases, put
$r_{ijk}=e_{a_{ijk}}^{1-h_k}$ and, on $\tau=ijkl$, write
\begin{equation}\label{eq:abbrev}
 e=e_{a_{ijk}},\qquad
 H=\frac{e_{a_{ijl}}e_{a_{jkl}}}{e_{a_{ikl}}e_{a_{ijk}}},\qquad
 \gamma=g_{kl},\qquad \alpha=\alpha_g(a,b)_\tau .
\end{equation}
By the definition of $q_h$ and \eqref{eq:T4},
\[
 q_h(\tau)q_{\bar h}(\tau)=e^\gamma/\alpha,\qquad
 \alpha_0(TA,TB)_\tau=H^{1-h_l}\alpha,\qquad
 (\delta r)_\tau=H^{1-h_l}e^\gamma .
\]
Thus $q_hq_{\bar h}\alpha_0(TA,TB)=\delta r$. Taking coboundaries
eliminates $r$, since $\delta^2r=1$. Conjugating the formula for
$\bar h$ and using \eqref{eq:uniform-T} gives
\[
 \ov{Z_g^+(a,b)}
 =\frac{Z_0^+(A,B)}{(\delta q_{\bar h})\,\delta\alpha_0(TA,TB)}
 =(\delta q_h)\,Z_0^+(A,B).\qedhere
\]
\end{proof}

\begin{corollary}\label{cor:decorated}
Every ordered Pachner identity holds with a flat background $g$.
\end{corollary}

\begin{proof}
The initial ball $B_I=\partial\Delta(I)*\Delta(I^c)$ is a cone with
apex any $v\in I^c$. Put $h_v=0$ and $h_i=g_{vi}$ elsewhere.
Flatness on the triangles $vij$ gives $g=\delta h$.
Extend $h$ arbitrarily to any new vertex and put $g=\delta h$ on
the new edges. We now have one primitive for both sides.

Choose an ordinary orientation of the ball and write its incidence
signs as $\epsilon^0_\sigma$. Compatibility with the local frames says
$\epsilon_\sigma=\epsilon^0_\sigma(-1)^{h_{m_\sigma}}$, after a possible
uniform change of $h$. Lemma~\ref{lem:untwist}, conjugated when
$\epsilon^0_\sigma=-1$, replaces each actual tensor by the ordinary
untwisted tensor times $((\delta q_h)_\sigma)^{\epsilon^0_\sigma}$.
The opposite incidence signs cancel the interior tetrahedral phases.
The same phase remains on the common boundary of the two balls. Relabelling by
$T^{h}$ is a bijection and preserves dimensions, so
Theorem~\ref{thm:pachner} gives the result.
\end{proof}

\subsection{Changing the vertex frames}
\begin{lemma}\label{lem:frames}
Changing the frames by a vertex function $t$ replaces $g$ by $g'=g+\delta t$,
the labels by $a'_{ijk}=T^{t_k}a_{ijk}$ and $b'_{ijkl}=T^{t_l}b_{ijkl}$, and the
signs by $\epsilon'_\sigma=\epsilon_\sigma(-1)^{t_{m_\sigma}}$. This does not change
the closed sum \eqref{eq:B}. In particular, for $g=0$ the closed sum is
invariant under reversal of the orientation.
\end{lemma}

\begin{proof}
On each pentachoron choose $h$ with $g=\delta h$. Untwisting the
original labels by $h$ and the new labels by $h+t$ gives the same
$A,B$. We compare the phases in Lemma~\ref{lem:untwist} so that the
answer is independent of this local choice of $h$.

On $\tau=ijkl$ use \eqref{eq:abbrev} and put $\mu=t_k$, $\nu=t_l$.
Define the phase
\[
 \beta_\tau=
 \begin{cases}
 e^{\gamma\mu},&\nu=0,\\
 e^{\gamma\mu+\gamma+\mu+1}/(H\alpha),&\nu=1.
 \end{cases}
\]
We claim that
\begin{equation}\label{eq:gauge-local}
\begin{aligned}
 \bigl(Z^+_{g'}(a',b')\bigr)^{\ast t_4}
   &=(\delta_g\beta)_{01234}\,Z_g^+(a,b),\\
 (\delta_g\beta)_{01234}
   &=\beta_{1234}\beta_{0234}^{-1}\beta_{0134}
      \beta_{0124}^{-1}\beta_{0123}^{\ast g_{34}}.
\end{aligned}
\end{equation}
Indeed, put $c_{ijk}=e_{a_{ijk}}^{h_k t_k}$. By \eqref{eq:T4},
$\alpha'=\alpha_{g'}(a',b')_\tau=H^\nu\alpha$. Substitution gives
\[
 \frac{q'_{h+t}(\tau)}{q_h(\tau)}
     =\beta_\tau^{\ast h_l}(\delta c)_\tau,\qquad
 (\delta c)_\tau=H^{h_l\nu}e^{h_l\nu+h_k\mu},
\]
where the prime denotes the new data. Explicitly, both sides of the
first equality have the following values.
\[
\begin{array}{c|cc}
        & \nu=0 & \nu=1\\ \hline
 h_l=0  & 1     & e^{\gamma+\mu+1}/(H\alpha)\\
 h_l=1  & e^\mu & e^\gamma\alpha
\end{array}
\]
Taking coboundaries removes $\delta c$. Apply Lemma~\ref{lem:untwist}
to the two labellings and conjugate by $\ast h_4$. Each phase
$\beta_\tau^{\ast h_l}$ becomes $\beta_\tau^{\ast g_{l4}}$.
Only $0123$ can acquire a conjugation, giving \eqref{eq:gauge-local}.

With the signs $\epsilon'_\sigma=\epsilon_\sigma(-1)^{t_{m_\sigma}}$
the total phase is
\[
 \prod_\sigma\prod_{\tau\prec\sigma}
 \beta_\tau^{\epsilon_\sigma
          (-1)^{p(\sigma,\tau)+g_{l_\tau m_\sigma}}}=1,
\]
because the two exponents at every tetrahedron are opposite by
\eqref{eq:orient}. The label substitution is a bijection preserving all
dimensions. Finally, $t\equiv1$ leaves $g=0$ fixed and reverses all
simplex signs.
\end{proof}

\section{Branchings and generalised triangulations}\label{sec:refine}

To apply Pachner's theorem \cite{Pachner}, we first pass to a genuine
simplicial complex and remove the dependence on the branching.

\begin{lemma}[Refinement]\label{lem:refine}
Let $K$ be a generalised triangulation as in Section~\ref{sec:statesum}.
Perform two rounds of stellar subdivisions of all faces in descending
dimensions $4,3,2,1$. The first round yields a regular cell complex, and the
second a genuine simplicial complex $K''$.
\begin{enumerate}[label=\textup{(\alph*)}]
\item Each stellar subdivision in these rounds is realised by ordered
 Pachner replacements on abstract balls, with the boundary identifications
 imposed afterwards. Hence $B(K)=B(K'')$ for every branched $K$, where the
 branching is transported through the ordered moves to the
 canonical branching by face dimension, and the background $g$ is
 extended by flatness.
\item On a simplicial complex, any two branchings are connected through the
 canonical branching of the barycentric subdivision. Hence $B$ is independent
 of the branching.
\end{enumerate}
\end{lemma}

\begin{proof}
\emph{The abstract star.}
Work with face occurrences, since different cells may have the same
global vertices. At the start of the dimension-$k$ stage each
pentachoron consists of one original $k$-face occurrence followed by
a flag of centres of higher cofaces. Thus the occurrences of the
face $\sigma$ to be subdivided are separated. Its star is an abstract
join $\sigma*L$ with any remaining identifications on the boundary.
Here $L$ is the barycentric subdivision of the original normal link
and has embedded simplex closures.

\emph{One stellar subdivision.}
Let $b$ be the new centre of $\sigma$. For $k=4$ a single $1\to5$
move suffices. For $k=3,2,1$ the link $L$ is a $0$-, $1$- or
$2$-sphere, respectively.
Order its facets by the two-point order, a cyclic edge order, or a
shelling of the disk obtained by deleting one triangle from a
$2$-sphere, followed by that triangle. Such disk shellings exist by
induction. A boundary triangle whose boundary intersection has an
isolated vertex splits the disk into smaller disks, in one of which a
removable boundary triangle can be chosen. This also applies to
incidence complexes with parallel cells and embedded simplex closures.
Every nonempty proper prefix and complementary suffix of the resulting
link order is a ball.

At each step let $P$ consist of the link facets already processed
and $Q$ of those still to come. With $F=P\cap Q$ the current star is
\[
 \sigma*Q\ \cup\ b*\partial\sigma*P\ \cup\ b*\sigma*F.
\]
We use augmented-complex conventions. The complex consisting of the empty
face is different from the void complex. In particular, the frontier
between the two points of a $0$-sphere contributes $b*\sigma$.
For the next link facet $\lambda$, write $C=P\cap\lambda$ as the union
of $r$ facets of $\partial\lambda$, and let $C'$ be the union of the
remaining facets. The replacement
\[
 \sigma*\lambda\ \cup\ b*\sigma*C
 \quad\longleftrightarrow\quad
 b*\partial\sigma*\lambda\ \cup\ b*\sigma*C'
\]
is the $(r+1)\to(5-r)$ Pachner move on the six abstract vertex
occurrences of $\sigma,\lambda,b$. The first step has $r=0$ and inserts
$b$ by a $1\to5$ move. The last has $C=\partial\lambda$.

\emph{Incidences.}
The old common face has exactly the displayed incident pentachora.
In the two-dimensional link, a frontier edge has one unprocessed
incident triangle. If two frontier edges meet at a vertex of
$\lambda$, its unprocessed link is an interval whose endpoints are
joined by the edge supplied by $\lambda$, so it has no further edge.
The lower-dimensional cases are immediate. The new common face is
absent from the processed incidence complex. Thus all interior cells
of the move are distinct and have no exterior incidences. Apply the
tensor identity on the abstract ball before imposing any boundary
identifications and contracting with the exterior. Only the prescribed
interior cells are inserted or removed, so the normalising factor
changes by exactly the required power of $D$. Each move transfers $\lambda$ from $Q$ to $P$, giving
$b*\partial\sigma*L$ at the end.

\emph{The two rounds.}
One descending round is barycentric subdivision. Its flag simplices
have vertices of distinct original face dimensions. A boundary
identification preserving those dimensions and their barycentric
coefficients fixes every point. The first round therefore has embedded
simplex closures and is a regular simplicial cell complex. Its next
barycentric subdivision is the order complex of its face poset.
Inclusions have no incidence multiplicity, and a chain is determined
by its vertices. This is a genuine simplicial complex.

\emph{Branchings and frames.}
Put $b$ after all vertices of $\sigma$ and before the higher-dimensional
face centres in $L$. Each local six-vertex model then has a compatible
order, and the endpoint has the canonical order by face dimension.
For a flat background, choose a vertex occurrence $v$ of $\sigma$ and
set $g(v,b)=0$ and $g(b,w)=g(v,w)$ on each new edge occurrence. Flatness on the
old triangles implies flatness on the new ones. Trivial face
stabilisers ensure agreement on matching occurrences, while parallel
edges remain distinct. Other choices of the new frame are covered by
Lemma~\ref{lem:frames}.

Finally, for two initial branchings use the same descending construction
and choose $v$ by one fixed auxiliary enumeration, independent of the
branching. Carry the same old frames. The resulting canonical branching
and background agree at the endpoint. Reversing one sequence therefore
proves branching independence.
\end{proof}

\begin{proof}[Proof of Theorem~\ref{thm:invariance}]
Lemma~\ref{lem:refine} reduces us to simplicial triangulations with
a free choice of branching. Pachner's theorem connects any two such
triangulations of the same PL manifold by bistellar moves. For each
move, order its six vertices and extend this order to the remaining
vertices. Apply Corollary~\ref{cor:decorated} and use
Lemma~\ref{lem:frames} to change frames as needed.
\end{proof}

\section{Evaluation without a branching}\label{sec:reorder}

The K3 triangulation $X_K$ admits no branching. In twelve triangles
the three edges are cyclically identified with a single loop, so
either orientation of the loop gives a cycle. We evaluate the oriented
sum ($g=0$) by keeping the triangle labels fixed and changing the
channel basis on each tetrahedron.

In this section only, a spin $j=0,1,2,3$ denotes the label $2j$ of
Section~\ref{sec:data}. This convention applies to every argument of
$F$, $\N$ and $d$. For a pentachoron of sign $\epsilon$ with
tetrahedral channels $j_\tau$ put
\begin{equation}\label{eq:normleg}
 \widehat W^\epsilon=W^\epsilon\prod_{\tau\prec\sigma}
 \frac{(-1)^{j_\tau}}{\sqrt{d_{j_\tau}}},\qquad
 (\sqrt{d_j})=(1,u,u,1).
\end{equation}
The two factors on a shared tetrahedron multiply to its weight
$1/d_{j_\tau}$.

\subsection{The re-ordering law}
Let $t_k$ label the triangle opposite vertex $k$ in an ordered
tetrahedron, $0\le k\le3$. The basis of its channel space $\cH(t)$
is indexed by $f$ with $\N_{t_1t_3}^f=\N_{t_2t_0}^f=1$.
Let $s=\pm1$ compare this order with the orientation induced from
the incident pentachoron. The swap $s_k=(k,k+1)$ sends
$(s,t)$ to $(-s,s_kt)$. Write
$\theta_j=\zeta_8^{j(j+1)}$ and $\omega_j=(-1)^j\zeta_8^{-j(j+1)/2}$.
The entries of $C_k(s,t)\colon\cH(t)\to\cH(s_kt)$, with column
$f$ the old channel and row $f'$ the new one, are
\begin{align*}
 C_0(s,t)_{f'f}&=(\theta_{t_3}/\theta_{t_2})^s\,F(t_0,t_3,t_1;t_2;f',f),\\
 C_1(s,t)_{f'f}&=\theta_{t_0}^{-s}(\omega_{t_1}\omega_{t_2})^{-s}\omega_{f'}^{\,s}\omega_f^{\,s}\,F(t_0,t_1,t_3;t_2;f',f),\\
 C_2(s,t)_{f'f}&=F(t_0,t_3,t_1;t_2;f',f),
\end{align*}
where the factors involving $\theta$ remove a projective ambiguity.
If we omit these factors but retain the half-twists $\omega$, the
two words $s_0s_1s_0$ and $s_1s_0s_1$ differ by the full twist
$\theta_{t_3}^{\,s}$. We found the correction factors by solving a
linear system over $\Z/8$ and checked the resulting matrices directly.

\begin{proposition}\label{prop:reorder}
The following identities hold over both $\F_{113}$ and $\F_{257}$.
\begin{enumerate}[label=\textup{(\alph*)}]
\item The matrices have the indicated channel support and satisfy
 \[
 C_k(-s,s_kt)\,C_k(s,t)=1,\qquad
 C_k(-s,t)^{\mathsf T}C_k(s,t)=1 .
 \]
 They obey the braid relations $s_0s_1s_0=s_1s_0s_1$ and
 $s_1s_2s_1=s_2s_1s_2$, and the commutation relation $s_0s_2=s_2s_0$.
 For each prime we checked these relations and the support for both
 signs and all tuples with a nonempty channel basis ($3264$ checks).
\item For both orientations and each adjacent swap of the five vertices,
 \[
 \widehat W_{\text{new}}
 =\bigl(\bigotimes_{\text{3 affected facets}}C\bigr)\widehat W_{\text{old}} .
 \]
 Each tensor carries the sign of its order. The three affected facets
 contain both exchanged vertices. We compared the full tables, with $411\,904$ nonzero entries at $p=113$ and
 $411\,584$ at $p=257$.
\end{enumerate}
\end{proposition}

Part (a) makes transport independent of the word representing a
permutation. Thus the eight table comparisons in (b) suffice for all
$120$ orders.

\begin{definition}
Fix $p\in\{113,257\}$. Let $K$ be an oriented generalised
triangulation satisfying the hypotheses of Section~\ref{sec:statesum}.
Choose a local order on each pentachoron and a reference order on
each tetrahedron. Transport the five legs of
$\widehat W_\sigma^{\epsilon_\sigma}$ to their respective reference
orders and contract, including a factor $d_a$ for each triangle.
Denote the result multiplied by $D^{2(N_0-N_1)-\chi}$ by $B'_p(K)$.
\end{definition}

\begin{proposition}\label{prop:Bprime}
For $p\in\{113,257\}$, $B'_p(K)$ is independent of all these choices. If $K$ is branched, then
$B'_p(K)=B_p(K)$. Moreover $B'_p(K)=B_p(M)$ for the closed PL manifold $M=|K|$.
\end{proposition}

\begin{proof}
Changing a pentachoron order has no effect by
Proposition~\ref{prop:reorder}(b) and path independence. Changing
a reference order applies $C_k(s,t)$ and $C_k(-s,t)$ to the two
incident legs, one swap at a time. Their pairing is unchanged by (a).

For a branching, use its orders throughout. All transports are then
trivial and \eqref{eq:normleg} restores the weights of \eqref{eq:B}.
For general $K$, choose compatible orders locally for each move in the
refinement of Lemma~\ref{lem:refine}. Order independence permits a
fresh choice at every step. The Pachner identities therefore give
$B'_p(K)=B'_p(K'')=B_p(K'')$, and Theorem~\ref{thm:invariance} applies.
\end{proof}

\section{Connected sums}\label{sec:gluing}

We return to doubled labels and work over $\F_{113}$. Cutting along
an embedded tetrahedron produces a boundary $S$ consisting of two
tetrahedra with their boundaries identified. This PL $3$-sphere has
$f$-vector $(4,6,4,2)$ and labels
$\lambda=(a_{012},a_{013},a_{023},a_{123},b_0,b_1)$.
We use \eqref{eq:Psi} with $Z_g^\epsilon$ in place of $W^\epsilon$,
taking square roots as in \eqref{eq:normleg} before specialisation.
On the cap and cylinder we take $g=0$ and the ordinary orientation signs.

\begin{lemma}[Cap and cylinder]\label{lem:cap}
The two-pentachoron cone on $S$ has boundary vector
\[
 v(\lambda)=D^{-3}\sqrt{d_{a_{012}}d_{a_{013}}d_{a_{023}}d_{a_{123}}}\;\delta_{b_0b_1}
\]
on admissible labellings, with $v^{\mathsf T}v=1$. The staircase triangulation of
$S\times[0,1]$, with $8$ pentachora and $f$-vector $(8,22,28,22,8)$, has matrix
$P=vv^{\mathsf T}$. We checked every coordinate over $\F_{113}$,
extending by zero on inadmissible labellings. Of the $4^6=4096$
assignments, $160$ give nonzero entries of $v$. They index the
$160\times160$ support of $P$.
\end{lemma}

\begin{proposition}\label{prop:product}
$B_{113}(M\#N)=B_{113}(M)\,B_{113}(N)$ for closed connected PL $4$-manifolds $M,N$.
\end{proposition}

\begin{proof}
In a branched triangulation of $M$ perform four nested $1\to5$ moves,
each time choosing a pentachoron containing all previously inserted
centres. Place each new centre last in the branching. The four centres
span an embedded tetrahedron inside the original open pentachoron.
Choose their frames consistently there, so $g=0$ on its edges.

Cutting along this tetrahedron gives a piece $X$ with $\partial X=S$.
Capping with the cone recovers $M$, so $B_{113}(M)=\Psi_X^{\mathsf T}v$.
Do the same for $N$ to obtain $Y$. Joining the two boundaries by the
cylinder and applying Lemma~\ref{lem:cap} gives
\[
 B_{113}(M\#N)=\Psi_X^{\mathsf T}P\Psi_Y
 =(\Psi_X^{\mathsf T}v)(v^{\mathsf T}\Psi_Y)=B_{113}(M)B_{113}(N).
\]
The orientation of a summand does not matter by Lemma~\ref{lem:frames}.
\end{proof}

\subsection{Triangulations of \texorpdfstring{$M_0$ and $M_1$}{M0 and M1}}\label{sec:sum-triangulations}
For explicit triangulations we glue the two boundary spheres directly,
omitting the cylinder. Perform the four subdivisions once per summand.
To attach a further summand, cut along either tetrahedron of the
previous seam.

Each $1\to5$ move adds $d=(1,5,10,10,4)$ to the $f$-vector.
Each cut adds one tetrahedron, and gluing removes the face counts
of $S$. Thus two cuts and one gluing subtract $c=(4,6,4,0,0)$.
We obtain
\[
\begin{aligned}
f(M_0)&=f(X_R)+11f(X_H)+48d-11c
       =(62,248,602,655,262),\\
f(M_1)&=f(X_R)+f(X_K)+8d-c
       =(31,69,196,225,90).
\end{aligned}
\]
Both have Euler characteristic $23$. The facet pairings and isomorphism
signatures are in the directory \path{anc/connected_sums/} of
\cite{ComputationalSupplement}.

\section{Evaluation on the three summands}\label{sec:values}

We store only nonzero tensor entries. When combining two tensors,
we match their common labels and sum over each label that occurs
in no other factor. For $X_R$ we fix four triangle labels, evaluate
the resulting $4^4=256$ slices separately and add their contributions.
For $X_K$ we use the transport of Section~\ref{sec:reorder}.
For $X_H$ we contract directly in $\cR$.

The raw sum omits the factor $D^{E_D}$ of \eqref{eq:B}, where
$E_D=2(N_0-N_1)-\chi$.
\begin{center}
\begin{tabular}{@{}lccccc@{}}
\toprule
Input & $f$-vector & $E_D$ & Raw sum in $\F_{113}$ & $B_{113}$ & Method\\
\midrule
$X_R$ & $(3,8,12,10,4)$ & $-11$ & $56$ & $99$ & branched, $g\ne0$\\
$X_H$ & $(5,6,14,15,6)$ & $-6$ & --- & $2$ & branched, exact\\
$X_K$ & $(24,27,108,135,54)$ & $-30$ & $32$ & $99$ & unbranched, $B'_{113}$\\
\bottomrule
\end{tabular}
\end{center}
For $X_R$ and $X_K$ the normalisations give
$D^{-11}\cdot56=99$ and $D^{-30}\cdot32=49\cdot32=99$ in $\F_{113}$.
For $X_H$ we reduce the exact result $B(X_H)=2$.
The reflected triangulation of $X_K$ gives a different network
but the same raw sum $32$, as expected by Lemma~\ref{lem:frames}.

\subsection{Size of the K3 calculation}
The network for $X_K$ has $54$ tensors with $7$ to $15$ labels each.
Along the chosen contraction tree, every intermediate tensor has at most
$18$ labels. The largest table has about $6.3$ million nonzero entries.
Once the network and contraction tree are given, the contraction takes
about a minute on a desktop computer.

The saving from the re-ordering law is substantial. A sequence of $130$
Pachner moves takes $X_K$ to a branched triangulation with $112$
pentachora. The contraction trees we found for this triangulation
require at least $35$ labels on an intermediate tensor. For the
$16$-vertex triangulation of Casella and K\"uhnel \cite{CK}, with
$f$-vector $(16,120,560,720,288)$, the corresponding figure is about $318$.

\begin{remark}\label{rem:second}
At $p=257$ the raw sum for $X_K$ is $143$ and $D^{-30}=36$, giving
$B'_{257}(X_K)=8$. The two residues $99$ and $8$ agree with the
reductions of $-2^{11}$ at the respective primes. They do not determine
$B(X_K)$ in characteristic zero. Theorem~\ref{thm:main} needs only
$99\ne14$ in $\F_{113}$.
\end{remark}

\section{The three triangulations}\label{sec:topology}

\subsection{Manifolds}
The isomorphism signatures of $X_R$ and $X_H$ are
\[
\begin{array}{c@{\quad}l}
X_R&\texttt{eLMQcbcddcddaaaa8a8a8a8a8a},\\
X_H&\texttt{gALAMQaacdcdeeffPbgaVbaaJafbyaJafbva},
\end{array}
\]
and that of $X_K$ is the concatenation of the four lines
\begin{quote}\footnotesize\ttfamily
\noindent 2ALAMMvAwvPLQwvPwLQPMvPQQQQLQPAwwALQQAAQPPzQPPaaddceffggikqpmllsorsquxwutt\par
\noindent vxxFyyzzAABBCCDDJKIIGGHHMKLLNNOOPPQQSSUUTTVVWWXZZZ0011TbgaiaiakaqaaaMbaawa\par
\noindent UbjbabPa5ayaGauara3bmagaNaUbybNa2aRa2aibbawboaraPbJa2aKaya1aqbub2afbPaZaUb\par
\noindent cayaGawaca-aLb+aoatbfaNabagajaya1axbybrbebubgaubFbtbfaFbFbFbqbzaoaPboa
\end{quote}
The face counts in Section~\ref{sec:values} give Euler characteristics
$1,4,24$, respectively. Transport of orientations shows that only $X_R$
is nonorientable. The facet pairings have embedded open faces and
trivial face stabilisers. We verified that every vertex link is a PL
$3$-sphere by reducing it to the double of a tetrahedron. At each step
we checked the legality of the Pachner move, edge collapse, $2$--$0$
or $2$--$1$ move. The $24$ links of $X_K$ require about $200$ moves
in total, and the largest contains $234$ tetrahedra. Thus all three
triangulations give closed PL $4$-manifolds.

\begin{proposition}\label{prop:rp4}
$X_R$ is PL homeomorphic to $\RP^4$.
\end{proposition}
\begin{proof}
Take the antipodal quotient of the boundary of the $5$-dimensional
cross-polytope. The sixteen pentachora of this triangulation of
$\RP^4$ correspond to sign vectors modulo simultaneous reversal. Fix the zeroth sign positive and encode
the other four signs by the bits of $s\in\{0,\ldots,15\}$. Across
facet $f$ the gluing permutation is the identity and the new index is
\[
\begin{cases}
s\mathbin{\mathrm{xor}}15,&f=0,\\
s\mathbin{\mathrm{xor}}2^{f-1},&1\leq f\leq4.
\end{cases}
\]
Collapse edge $0$, then edge $5$, using Regina's canonical labelling
from the current isomorphism signature before each move. Both moves
are legal and the final signature is that of $X_R$.
\end{proof}

The triangulation $X_R$ is also isomorphic to the cellulation (J3) of $\RP^4$
in \cite[arXiv v2, Appendix~J.1, Eq.~(J3)]{TKBB}.

\subsection{Fundamental groups}
Taking the edges outside a maximal tree as generators and the triangles
as relators gives, after Tietze simplification,
\[
\begin{aligned}
\pi_1(X_K)&=\langle a,b,c,d\mid a,c,d,db,c^3\rangle=1,\\
\pi_1(X_H)&=\langle a,b\mid b,b^{-1}a\rangle=1,\\
\pi_1(X_R)&=\langle t\mid t^2\rangle=\Z/2.
\end{aligned}
\]

\subsection{Intersection forms}
Orient $X_H$ and $X_K$. To compute the intersection of two dual
$2$-cycles, we replace one by a homologous cycle in the original
triangulation. Write $D_2$ and $\partial_2$ for the dual and primal
boundary matrices in degree two.

Each dual $2$-cell consists of flags
$\text{triangle}<\text{tetrahedron}<\text{pentachoron}$.
Choose vertex $0$ once in the intrinsic numbering of each global
face and transport it through the face embeddings. Send the barycentre
of each face to this vertex. The resulting vertex map is a simplicial
approximation to the identity. Keeping the oriented images of the flags
and discarding degenerate triangles gives a matrix $M$ from dual to
primal $2$-chains.

A triangle meets only its own dual $2$-cell, transversally in one point.
The corresponding diagonal entry of the intersection matrix $S$ is the
orientation sign of an incident pentachoron times the sign of the
face-embedding permutation. We checked independence of the incident
pentachoron. For the matrix $C$ of integral dual cycles obtained by
Smith normal form we verify
\begin{equation}\label{eq:input-pairing}
D_2C=0,\qquad \partial_2MC=0,\qquad
Q=C^{\mathsf T}SMC=Q^{\mathsf T}.
\end{equation}
Thus $Q$ pairs the columns of $C$ with their homologous images in $MC$.

By simple connectivity, $H_2$ is free of rank $\chi-2$ and unimodular.
The matrices $C$ have the required $2$ and $22$ columns, respectively,
and $\det Q=-1$ in both cases. Since passing to an index-$m$ sublattice
multiplies the Gram determinant by $m^2$, the columns represent a basis
of $H_2$.

For $X_H$ the result is
\[
Q_H=\begin{pmatrix}-4&1\\1&0\end{pmatrix}
\cong H:=\begin{pmatrix}0&1\\1&0\end{pmatrix},
\]
by replacing the first basis vector $e$ by $e+2f$. For $X_K$ the
$22\times22$ matrix $Q_K$ is even, and a rational congruence diagonalises it
with three positive and nineteen negative entries. Consequently
\[
\det Q_K=-1,\quad \sigma(Q_K)=-16,\quad
Q_K\cong(-E_8)^{\oplus2}\oplus3H
\]
by the classification of indefinite even unimodular forms \cite{MH}. As an independent
check on the topological types, we used Regina to verify the vertex links,
the fundamental groups and, for $X_H$ and $X_K$, the intersection forms.

\subsection{Homeomorphism}
By Freedman's classification, every even unimodular form is realised by a
closed simply connected topological $4$-manifold, and two such oriented
manifolds with isometric forms are homeomorphic by an orientation-preserving
homeomorphism \cite{Freedman,FQ}. Their Kirby--Siebenmann invariant is
$\sigma/8\bmod2$.

\begin{lemma}[Kreck]\label{lem:kreck}
If $N$ is a closed connected nonorientable $4$-manifold and $A$ is closed,
connected and oriented, then $N\#A\cong_{\mathrm{TOP}}N\#(-A)$, also inside an
iterated connected sum with other summands fixed.
\end{lemma}
\begin{proof}
Move the attaching ball of $A$ around an orientation-reversing loop in $N$,
avoiding the other attaching balls. It returns with the opposite local
orientation, which changes the gluing to the one for $-A$. Isotopy extension
gives the homeomorphism \cite[p.~247]{Kreck}.
\end{proof}

\begin{proof}[Proof of Theorem~\ref{thm:main}]
Part (a) follows from Section~\ref{sec:values} and Proposition~\ref{prop:Bprime},
and (b) from Proposition~\ref{prop:product}.

For (c), let $Y=S^2\times S^2$ and let $E$ be the closed simply connected topological manifold with form
$E_8$. By Freedman's classification and the calculations above,
\[
X_H\cong_{\mathrm{TOP}}Y,\qquad
X_K\cong_{\mathrm{TOP}}(-E)\#(-E)\#3Y .
\]
After taking the connected sum with $X_R$, Lemma~\ref{lem:kreck} allows
us to reverse the orientation of one copy of $-E$. Thus
\[
X_R\#X_K\cong_{\mathrm{TOP}}X_R\#E\#(-E)\#3Y.
\]
The simply connected manifold $E\#(-E)$ has the form
$E_8\oplus(-E_8)\cong8H$ \cite{MH} and Kirby--Siebenmann invariant $1+1=0$, so
it is homeomorphic to $8Y$. Since $E$ admits no PL structure, these
decompositions are topological. We conclude that
\[
M_1\cong_{\mathrm{TOP}}X_R\#11Y\cong_{\mathrm{TOP}}M_0.
\]
A PL homeomorphism would contradict $30\ne83$ by
Theorem~\ref{thm:invariance}.
Every closed PL $4$-manifold has a compatible smooth structure,
and a diffeomorphism between compatible smoothings would induce a PL
homeomorphism.
\end{proof}

\subsection{Kreck's manifolds}\label{sec:provenance}
The Regina~7.4.1 source records that $X_H$ and $X_K$ were constructed by
Burke from Kirby diagrams of the standard $S^2\times S^2$ and K3 surface,
followed by simplification \cite{Burke,Regina}. This documented construction
identifies $M_0$ and $M_1$ with Kreck's particular PL manifolds.
The homeomorphism proof above is independent of this identification.
The $54$-pentachoron triangulation of K3 printed in
\cite[arXiv v1, Appendix~D.1]{Burke} has $f$-vector $(25,30,110,135,54)$
and is a different triangulation. The accompanying files give no
Pachner-move path between it and $X_K$.

\section{Discussion}

The summand $\RP^4$ plays two roles. An orientation-reversing
loop lets us change the sign of one $E_8$ summand in the homeomorphism proof.
In the state sum, time reversal supplies the weights on $\RP^4$, and
$B_{113}(X_R)\ne0$ preserves the distinction under gluing.

At $f=0$ the proof uses only the local data and the triangulations.
It is independent of Rokhlin's theorem, $\mathrm{Pin}^+$ bordism and
the $\eta$-invariant. The companion preprint
\cite[Sections~2.5 and~6.6]{HoehnEta} studies the characteristic-zero values and their
relation to the $\eta$-invariant. Its argument uses additional identities
for the fermionic construction.

It would be interesting to evaluate the state sum by direct contraction
on a triangulation of the Cappell--Shaneson fake $\RP^4$ \cite{CS}.
Do other super-modular categories, or a nonzero fermionic background
$f$, distinguish further exotic pairs?

\appendix

\section{Computations and reproducibility}\label{app:comp}

\subsection{Scope of the checks}
Here \emph{exact} denotes arithmetic in $\cR$ and a prime $p$ denotes arithmetic in $\F_p$.

\begin{center}\small
\begin{tabular}{@{}lll@{}}
\toprule
Calculation & Arithmetic & Scope\\
\midrule
Coherence and unitarity (Section~\ref{sec:data}) & exact & $224$ nonzero $F$, $24$ nonzero $R$\\
Time reversal \eqref{eq:T2}--\eqref{eq:T4} & exact & all admissible tuples\\
Isometries \eqref{eq:isometry} & exact & $15$ cases and conjugation\\
Closed value \eqref{eq:C6} & exact & $6$ pentachora\\
Re-ordering (Proposition~\ref{prop:reorder}) & $113$, $257$ & $3264$ checks and $8$ tables per prime\\
Cap and cylinder (Lemma~\ref{lem:cap}) & $113$ & $2$ and $8$ pentachora\\
$B_{113}(X_R)$ & $113$ & $4$ pentachora, $256$ slices\\
$B(X_H)$ & exact & $6$ pentachora\\
$B'_p(X_K)$ & $113$, $257$ & $54$ pentachora\\
Links, $\pi_1$ and forms (Section~\ref{sec:topology}) & $\Z$, $\Q$ & $3$ triangulations\\
\bottomrule
\end{tabular}
\end{center}

We also checked all $30$ isometries and $C_6$ at both primes.
The direct checks in Remark~\ref{rem:direct} used up to $4^{27}$
boundary coordinates over $\F_{113}$.

Two random choices of local orders on $X_K$ gave the same transported
tensors as Regina's orders. With random orders on unbranched
triangulations, $B'_{113}$ gave $1$ on $S^4$ and $2$ on $S^2\times S^2$.

\subsection{Arithmetic and contraction}
The exact C++ programs store the coefficients of $u^ji^k$,
$0\le j<4$, $0\le k<2$, as dyadic rationals with arbitrary-precision
numerators. In the K3 contraction the program packs each label
into two bits of a $64$-bit key. It matches shared labels by sorting
and binary search and accumulates products modulo $p$ in a hash
table. Floating-point estimates affect planning and storage only.
At $p=113$ the largest input and intermediate tables had
$425\,856$ and $6\,298\,368$ entries, respectively. The largest join
matched $110\,043\,392$ pairs. We compared the program with brute-force
summation on small networks.

\subsection{Reproducing the calculations}
Download the archive from Zenodo \cite{ComputationalSupplement}.
\begin{center}
\path{4D_Topology_Computational_Supplement.zip}
\end{center}
Work in \path{anc/} of a fresh extraction, since some programs write
results next to their sources. With Python assertions enabled, run
\begin{center}
\texttt{python run\_submission.py verify}
\end{center}
to verify digests and final sums with the standard library.
To rerun the code, install the dependencies in \path{README.txt}
and pass these arguments to \mbox{\texttt{python run\_submission.py}}.

\begin{center}\small
\begin{tabular}{@{}ll@{}}
\toprule
Argument & Calculation\\
\midrule
\texttt{small} & Exact evaluation on $X_H$\\
\texttt{rp4} & All slices for $X_R$ modulo $113$\\
\texttt{gluing} & Cap vector and rank-one cylinder modulo $113$\\
\texttt{reorder -{}-prime 113} & Tetrahedral relations and pentachoron covariance\\
\texttt{k3 -{}-prime 113} & Regeneration and contraction of the $X_K$ network\\
\texttt{incidence} & Branching, orientation background and neck checks\\
\bottomrule
\end{tabular}
\end{center}

For the second prime replace \texttt{113} by \texttt{257} in the
\texttt{reorder} and \texttt{k3} commands. The K3 program checks the regenerated network against its
archived digest and uses the stored contraction tree.

For the manifold checks and the construction of $M_0,M_1$ see
\path{anc/README.txt}, Section~2. For the exact local identities see
Section~3. The paths below are relative to \path{anc/}.

\begin{center}\small
\begin{tabular}{@{}ll@{}}
\toprule
Directory & Contents\\
\midrule
\path{pachner_prior/} & Exact local programs and C++ contraction engines\\
\path{records/local_exact/} & Coherence, isometry and $C_6$ results\\
\path{publication_audit/manifolds/} & Facet pairings, link moves and intersection forms\\
\path{combined_audit/} & Summand and gluing results, K3 network digests\\
\path{connected_sums/} & Facet pairings and construction records for $M_0,M_1$\\
\path{direct_pachner_summaries/} & Additional $2$--$4$ and $3$--$3$ comparisons\\
\bottomrule
\end{tabular}
\end{center}

The calculations used Python~3.12,
SymPy~1.14, Regina~7.4.1 \cite{Regina}, GMP and a C++17 compiler with
OpenMP. The contraction trees were found with cotengra \cite{cotengra}.

\section*{Acknowledgements}
The author thanks Matthias Kreck and David Yetter for discussions.

\section*{Statements and declarations}
\noindent\textit{Data and code availability.}
The programs, triangulations, contraction paths and
results used in Appendix~\ref{app:comp} are available on Zenodo
\cite{ComputationalSupplement} at \mbox{\url{https://doi.org/10.5281/zenodo.24615655}}.

\smallskip
\noindent\textit{Use of artificial intelligence.}
The author used ChatGPT (OpenAI) and Claude (Anthropic) in developing
the programs and drafting parts of the arguments. ChatGPT also assisted
with the revision of the manuscript.


\clearpage
\urlstyle{same}

\end{document}